\documentclass[11pt,a4paper]{article}
\usepackage[margin=24mm,top=24mm,bottom=25mm]{geometry}
\usepackage[T1]{fontenc}
\usepackage{lmodern}
\usepackage{amsmath,amssymb,amsthm,mathtools}
\usepackage{booktabs,tabularx,microtype,xcolor,fancyhdr}
\usepackage{hyperref}
\definecolor{ink}{HTML}{143449}
\definecolor{teal}{HTML}{006B66}
\definecolor{muted}{HTML}{445A64}
\hypersetup{colorlinks=true,linkcolor=teal,citecolor=teal,urlcolor=teal}
\allowdisplaybreaks[2]
\numberwithin{equation}{section}
\newtheorem{theorem}{Theorem}[section]
\newtheorem{proposition}[theorem]{Proposition}
\newtheorem{corollary}[theorem]{Corollary}
\theoremstyle{definition}
\newtheorem{example}[theorem]{Example}
\theoremstyle{remark}
\newtheorem{remark}[theorem]{Remark}
\newcommand{\E}{\mathbb E}
\newcommand{\Prob}{\mathbb P}
\newcommand{\ind}{\mathbf 1}
\newcommand{\dd}{\,\mathrm d}
\newcommand{\ed}[2]{\E\!\left[#1\,\ind_{\{#2\}}\right]}
\newcommand{\AL}{\widehat A}
\newcommand{\Fcal}{\mathcal F}

\newcommand{\Ree}{\operatorname{Re}}

\usepackage[affil-it]{authblk}

\author{Ioannis Dimitriou \footnote{ idimit@uoi.gr}\footnote{Corresponding author.}}
\affil{\small Department of Mathematics, 
	University of Ioannina, 
	45110, Ioannina, Greece.}
\title{Exact Tail Asymptotics for Higher-Order Multiplicative Lindley Recursions}

\begin{document}
\maketitle
\begin{abstract}
We investigate the tail behaviour of the minimal
solution of a higher-order multiplicative Lindley
recursion with a random number of predecessors.
For exponentially distributed service requirements
and generally distributed subtracted inputs, we
establish a sufficient condition for finiteness
and derive an exact asymptotic equivalent for the
workload tail. We identify the contribution of
multiplicative coefficients equal to one and
determine how coefficients accumulating near one
give rise to polynomial and stretched-exponential
corrections. We also investigate the transition
to the additive recursion as a constant multiplier
approaches one. Two distinct asymptotic scales
emerge, governing the accuracy of the relative
tail approximation and the transition of the
exponential decay rate, respectively.
\end{abstract}
\section{Introduction}\label{sec:intro}

Lindley-type recursions constitute a fundamental tool in the analysis of waiting times and workloads in queueing systems. In the standard single-server setting, the workload inherited
from the preceding customer is modified by the service requirement of that customer and the time elapsed until the next arrival; see \cite{asmussen2003applied}. However, in systems that involve synchronization, the initiation of an operation may depend on the completion of several predecessor operations. Such a dependence leads to higher-order Lindley equations, in which the workload is determined by the maximum of several predecessor contributions; see \cite{Karpelevich1994,OlveraRuiz2021}.

A different extension arises when an arriving customer makes a portion of the existing workload obsolete. In such a case, only a fraction of the inherited workload is carried forward. This gives rise to a
multiplicative version of the Lindley recursion
\cite{Boxma2021} (see also \cite{Dimitriou2026}), which is closely related to the
class of reflected autoregressive processes studied
in \cite{boxma2020,Dimitriou2025,dimitriou2024some}. 
Motivated by the aforementioned extensions, we
investigate a higher-order multiplicative Lindley
recursion with nonnegative autoregressive coefficients
taking values in $[0,1]$. Our main objective is to
determine how the distribution of these coefficients
affects the tail behaviour of the minimal solution
of the resulting distributional equation. Particular
emphasis is placed on the role of coefficients equal
to one and on the effect of coefficients taking
values arbitrarily close to one from below. Among
others, we consider the cases of constant, uniformly
distributed and beta-distributed autoregressive
coefficients.
\subsection{The model and its workload interpretation}

Let $N$ be a nonnegative integer-valued random variable
satisfying
\[
0<\E N<\infty,\qquad
\E N^{1+\eta}<\infty
\quad\text{for some }\eta\in(0,1].
\]
Conditional on $N$, let $(B_i,A_i,V_i)$, $1\leq i\leq N$,
be independent copies of a random vector $(B,A,V)$ whose
distribution does not depend on $N$. We assume that
$B\sim\mathrm{Exp}(\mu)$, $\mu>0$, that $A$ is a
nonnegative, almost surely finite random variable, and
that $0\leq V\leq 1$ almost surely. Moreover, $B$ is
independent of $(A,V)$, whereas dependence between $A$
and $V$ is allowed unless otherwise stated.

We consider the distributional equation
\begin{equation}
\label{eq:rde}
W\stackrel{d}{=}
\max\left\{0,\max_{1\leq i\leq N}
\{B_i-A_i+V_iW_i\}\right\},
\end{equation}
where the $W_i$ are independent copies of $W$, independent
of $N$ and of the branch variables $(B_i,A_i,V_i)$.
The right-hand side of \eqref{eq:rde} is understood to be
zero whenever $N=0$. The fixed-order case corresponds to
$N\equiv m$, whereas $N\equiv1$ yields the scalar
multiplicative Lindley recursion.

\paragraph{Workload interpretation.}
To provide a possible interpretation of \eqref{eq:rde},
consider an operation requiring the synchronization of
$N$ predecessor branches. In branch $i$, let $W_i$ denote
the workload inherited from its predecessor history.
Upon the occurrence of a new event, a fraction $1-V_i$
of this workload becomes obsolete, while an additional
amount of work $B_i$ is generated. If $A_i$ denotes the
processing capacity available before the next
synchronization epoch, the residual workload associated
with branch $i$ is
\[
[B_i-A_i+V_iW_i]^+.
\]
Assuming that the operation can commence only when all
predecessor requirements have been completed, its effective
workload is determined by the largest of these residual
workloads, leading to \eqref{eq:rde}.

In particular, $V_i=1$ corresponds to the complete retention
of the inherited workload, whereas $V_i=0$ corresponds to
its complete removal. Intermediate values of $V_i$ describe
partial obsolescence. The independence of the predecessor
workloads reflects the assumption of independent upstream
histories. This assumption is part of the recursive model.
Systems in which several branches are affected by a common
arrival epoch or a common external event may require an
extension allowing dependence among the branch variables.

\paragraph{Distributional assumptions.}
The exponential assumption on $B$ plays a central role in
the tail analysis. Its memoryless property allows us to
derive a differential identity for a rescaled
branch exceedance probability, involving the workload tail
evaluated at the random threshold $(x+A)/V$ on the event
$\{V>0\}$. This identity provides the basis for the
asymptotic analysis in Section~\ref{sec:tails}. This structure allows us
to quantify the contribution of multipliers close to one and
to derive exact tail asymptotics. The distribution of $A$ may
be general, including phase-type distributions.
The extension to general service distributions requires
additional arguments, since the differential identity used
in the proof is based on the exponential law of $B$. 

The additional moment assumption on $N$ is used to
quantify the error arising when the probability of at
least one branch exceedance is approximated by the
expected number of such exceedances. In conjunction with
the exponential moment estimate of Proposition~\ref{prop:existence}, it
ensures that the relative error in this approximation
decreases exponentially fast. A weaker logarithmic
moment condition is discussed in Remark~\ref{rem:offspring}.
\subsection{Related work}
The classical Lindley equation for a single-server queue is $W\stackrel{\mathrm d}{=}[X+W']^+$, where \(W'\) is an independent copy of \(W\); see \cite{asmussen2003applied}. Its higher-order version, with $X_i=B_i-A_i$,
$i=1,\ldots,m$,
replaces one predecessor by a maximum over several predecessors
\[
 W\stackrel{\mathrm d}{=}
 \left[\max_{1\le i\le m}(X_i+W_i)\right]^+.
\]

Higher-order Lindley equations arise in branching random walks and in
queueing systems with synchronization; see \cite{Karpelevich1994,Biggins1998}. The fixed-order additive equation is
exactly the case \(V_i\equiv1\) of \eqref{eq:model}. Karpelevich et al. \cite{Karpelevich1994}
identify a minimal tree solution and show that, in a strict stability
regime, the additive equation can also have a continuum of solutions. In \cite{OlveraRuiz2021}, the authors study a related additive equation with
a random number of branches, derived from a synchronized queueing model. Their analysis includes convergence from the finite system and
Cram\'er--Lundberg tail asymptotics. We study the recursion
\begin{equation}\label{eq:model}
 W\stackrel{\mathrm d}{=}
 \left[\max_{1\le i\le m}(X_i+V_iW_i)\right]^+,
\end{equation}
where \(V_i\in[0,1]\) are random branch-specific coefficients. For $N\equiv1$, equation \eqref{eq:rde} reduces to the
scalar multiplicative Lindley recursion studied by
Boxma et al.~\cite{Boxma2021}, who also identified the
extension to higher-order Lindley equations as a natural
direction for further research. Motivated by the extension suggested in ~\cite{Boxma2021}, we investigate the tail behaviour
of a higher-order multiplicative Lindley recursion.
Our main objective is to determine how the distribution
of the multiplicative coefficients, and in particular
its behaviour in a neighbourhood of one, affects the
asymptotic behaviour of the endogenous workload. In the uniform proportional model of Boxma et al.~\cite[Section 5]{Boxma2021}, the interarrival time $A$ is exponentially distributed and the
service time $B$ has a general distribution. Our analysis
considers the complementary distributional setting in which
$B$ is exponential and $A$ is generally distributed.
The exponential assumption on $B$ provides a direct route
to a differential equation for the rescaled branch tail.
We exploit this equation to study the higher-order recursion
with a random number of predecessors and to identify the
corrections to exponential decay generated by the behavior
of the multiplier near one.

In \cite{Dimitriou2025}, we investigated
Markov-dependent reflected autoregressive processes
described by recursions of the form
\[
W_{n+1}=[aW_n+S_n-A_{n+1}]^+,
\]
where $a\in(0,1)$, while in \cite{Dimitriou2026}
we considered a more general class of
Markov-modulated multiplicative Lindley-type
recursions of the form
\[
W_{n+1}=[V_nW_n+Y_n(V_n)]^+.
\]
In both cases, the workload at a given epoch depends
on a single predecessor workload. For \(m=1\), the recursion with \(V\equiv a\in(0,1)\) has the established interpretation that each arrival adds new work while making a fraction \(1-a\) of the existing workload obsolete; see \cite{boxma2020,Dimitriou2025,dimitriou2024some}. The case where the multiplicative coefficients depend on the state of the background Markov chain is treated, among others, in \cite{dimitriou2026vector}. Stability of scalar reflected affine recursions, including contractive coefficients, is treated in \cite{Whitt1990}. In the present work, we investigate a higher-order
distributional fixed-point equation involving a
possibly random number of independent predecessor
workloads. In particular, we do not assume the background Markov modulation or the rational-transform hypotheses used in \cite{Boxma2021,Dimitriou2025,Dimitriou2026}.

The distinction between the additive and multiplicative
higher-order Lindley recursions becomes particularly
apparent upon exponentiation. Indeed, setting $R=e^W$,
$R_i=e^{W_i}$ and $C_i=e^{B_i-A_i}$, equation
\eqref{eq:rde} takes the form
\begin{equation}
 R\stackrel{d}{=}1\vee
 \max_{1\leq i\leq N}C_i R_i^{V_i}.
 \label{eq:exp-rde}
\end{equation}
In the particular case where $V_i\equiv 1$,
\eqref{eq:exp-rde} reduces to the well-known
maximum-type recursive distributional equation
\[
 R\stackrel{d}{=}1\vee
 \max_{1\leq i\leq N}C_i R_i.
\]
Tail asymptotics for a more general version of the
latter equation were obtained in ~\cite[Theorem~3.4]{JelenkovicOlvera2015},
by applying implicit renewal theory on trees.
In particular, under appropriate moment and
nonarithmetic assumptions, their results yield
a Cram\'er--Lundberg asymptotic equivalent for the
minimal solution of the additive higher-order Lindley
equation. Such an asymptotic equivalent was also
obtained by Olvera-Cravioto and Ruiz-Lacedelli~
\cite[Theorem~2]{OlveraRuiz2021} in the context
of parallel queues with synchronization.

In the presence of multiplicative coefficients taking
values in $(0,1)$, the random powers in
\eqref{eq:exp-rde} destroy the homogeneity of the
corresponding maximum-type recursion. Consequently,
the aforementioned results do not directly apply.
An interesting question that arises in this case
concerns the extent to which the distribution of
the multiplicative coefficient, and in particular
its behaviour in a neighbourhood of one, affects
the tail behaviour of the minimal solution.

It should be noted that, for $N\equiv m$, the
addition of a deterministic branch with coefficients
$(A_{m+1}^{\rm aff},b_{m+1})=(0,0)$ embeds
\eqref{eq:rde} into the general class of max-affine
recursive distributional equations considered by
Neininger and R\"uschendorf~
\cite[Eq.~(3.3)]{neininger2005analysis}.
The associated contraction arguments and weighted
tree representations are closely related to
established methods for the analysis of recursive
distributional equations
\cite{Aldous2005,Athreya1985,ruschendorf2006stochastic}.
Exponential tail bounds for a class of max-recursive
sequences were obtained by R\"uschendorf and
Schopp~\cite{rueschoop}.

A further connection arises with the literature
on perpetuities and exponential functionals of
subordinators. To see this, consider the particular
case where $N\equiv 1$, $A\equiv 0$ and $0<V<1$
a.s. Then,
\[
 W\stackrel{d}{=}
 \sum_{n=1}^{\infty} B_n
 \prod_{j=1}^{n-1}V_j
 \stackrel{d}{=}
 \int_0^\infty e^{-\xi_t}\,dt,
\]
where $\{\xi_t,t\geq 0\}$ is a compound Poisson
subordinator with intensity $\mu$ and jump sizes
distributed as $-\log V$. The second distributional
identity follows by decomposing the integral over
successive Poisson arrival epochs. Tail asymptotics
for exponential functionals of L\'evy processes
were investigated by Maulik and Zwart~
\cite{maulik2006tail} and, more recently, by
Haas~\cite{haas2025precise} for subordinators.
Of particular relevance to the present work is
the dependence of the correction to exponential
decay on the behaviour of the jump-size distribution
in a neighbourhood of zero. Exact gamma-like tail
asymptotics for classes of perpetuities were also
obtained by Buraczewski et al.~
\cite{buraczewski2018perpetuities}.

The connection with the results of Haas~\cite{haas2025precise}
also extends to the methodology employed in the present
work. Indeed, in the particular case where $N\equiv 1$,
$A\equiv 0$ and $0<V<1$ a.s., the equation for the
logarithmic derivative derived in Section~\ref{sec:tails} reduces,
after a change of notation, to the corresponding equation
for the exponential functional of a compound Poisson
subordinator considered in~\cite[Eq.~(4.2)]{haas2025precise}.
In the present setting, the presence of the maximum
over a random number of predecessor workloads introduces
an additional nonlinear term, while the subtracted input
$A$ gives rise to a random affine argument in the
corresponding equation. A substantial part of our
analysis is devoted to controlling the errors arising
from these two features with sufficient precision to
obtain an exact asymptotic equivalent.

In the present work, we investigate these questions in a
setting involving both reflection and a random number of
independent predecessor subtrees. Of particular interest
is the combined effect of branching and multiplicative
discounting on the tail behaviour of the minimal solution.
An additional feature of our analysis is that the
distribution of the multiplicative coefficient may have
an atom at one, while assigning positive probability to
values arbitrarily close to one from below. As will be
shown, these two features of the multiplier distribution
play distinct roles in determining the asymptotic
behaviour of the workload tail.

To the best of our knowledge, exact tail asymptotics
for the minimal solution of a higher-order multiplicative
Lindley recursion, allowing for random branching,
reflection and branch-specific multiplicative coefficients
taking values arbitrarily close to one, have not been
previously established in this generality.

\subsection{Main contributions}

Motivated by the aforementioned works, we investigate
the tail behaviour of the minimal endogenous solution
of \eqref{eq:rde}. Our analysis focuses on the role of
the multiplicative coefficients in determining both
the exponential decay rate and the corrections to the
leading exponential term. We also investigate the
transition to the additive higher-order Lindley
recursion as the multiplicative discount vanishes.
Our main contributions are summarized as follows.

First, we establish a sufficient condition for the finiteness of the
minimal endogenous solution and for the existence of exponential
moments. The condition is expressed in terms of the branches for which
the multiplier equals one. In particular, it can hold even when
$\mathbb{E}N\,\mathbb{E}V^q\geq 1$ for every $q>0$, thereby covering
models for which the usual moment contraction argument is unavailable.

Second, we derive an exact asymptotic equivalent for the stationary
tail. Let $p(x)=\mathbb{P}(W>x)$. Then, we show that
\[
p(x)\sim C\exp\left\{
-\theta x+\int_{x_0}^{x}(r_y-r_\star)\,\mathrm{d}y
\right\},
\quad x\to\infty,
\]
where $C\in(0,\infty)$, $\theta=\mu-r_\star$, and $r_x$ is
determined by a scalar fixed-point equation involving only the distributions of the input random variables. An interesting feature of the above result is that
the exponential decay rate of the workload tail is
determined by the contribution of the branches for
which $V=1$, together with $\mu$ and $\E N$.
In particular, when $P(V=1)=0$, the exponential
decay rate coincides with the parameter $\mu$ of
the exponentially distributed service requirements,
irrespective of the distribution of $V$ on $[0,1)$.
However, as will be shown, the latter distribution,
and in particular its behaviour in a neighbourhood
of one, plays a crucial role in determining the
correction to the leading exponential term.
We further provide an estimate of the relative
error in the above approximation and derive a
necessary and sufficient condition under which
the workload tail admits a pure exponential
asymptotic equivalent.

Third, under a power expansion of the multiplier distribution near
one, we identify the polynomial and stretched-exponential corrections
to the leading exponential term. We show how the exponent governing
the amount of probability mass near one determines the form of these
corrections. In particular, we distinguish the regimes $\beta>1$,
$\beta=1$, and $0<\beta<1$, and derive higher-order corrections under
additional regularity assumptions. The analysis thus quantifies how
different multiplier distributions can produce markedly different
tail behavior even when their means coincide.

Finally, we focus on the particular case where
$V_i\equiv a\in(0,1)$ and investigate the behaviour
of the workload tail as $a\uparrow 1$.
An interesting observation is that, although
$W_a\uparrow W_1$ a.s. as $a\uparrow 1$, the
corresponding exponential decay rates exhibit a
discontinuity at $a=1$. Indeed, for any fixed
$a\in(0,1)$, the exponential decay rate equals
$\mu$, whereas, under the corresponding strict
stability condition, the exponential decay rate
of the additive higher-order Lindley recursion
equals $\theta_1<\mu$.

Motivated by the above observation, we investigate
the joint behaviour of $\mathbb P(W_a>x)$ as $a\uparrow 1$
and $x\to\infty$. To achieve this goal, we derive a uniform
estimate for the logarithm of the workload tail,
which enables us to determine the scale on which
the transition between the two exponential decay
rates takes place. We further investigate the
asymptotic behaviour of the multiplicative constant
appearing in the tail equivalent for fixed $a$,
as $a\uparrow 1$.

A related question concerns the range of values
of $x$ for which $\mathbb P(W_1>x)$ provides an accurate
relative approximation to $\mathbb P(W_a>x)$.
Interestingly, the investigation of this question
reveals the existence of two distinct asymptotic
scales. More precisely, the relative approximation
undergoes a transition on the scale
$x\asymp(1-a)^{-1/2}$, whereas the transition
between the corresponding exponential decay rates
takes place on the scale $x\asymp(1-a)^{-1}$.
Consequently, for thresholds satisfying
\[
(1-a)^{-1/2}\ll x\ll (1-a)^{-1},
\]
the two workload tails are logarithmically
equivalent, although
\[
\frac{\mathbb P(W_a>x)}{\mathbb P(W_1>x)}\longrightarrow 0,
\quad a\uparrow 1.
\]

The paper is organised as follows. Section~\ref{sec:tails} constructs the minimal endogenous solution,
establishes its finiteness under a sufficient exponential
moment condition, and derives the exact tail equivalent.
Section~\ref{sec:endpoint} examines how the distribution of the multiplier
in a neighbourhood of one determines the correction to
the leading exponential decay. Section~\ref{sec:crossover} investigates the
transition to the additive recursion as the constant
multiplier approaches one. Finally, Section~\ref{sec:numerics} numerically illustrates the theoretical findings.


\section{The endogenous solution and exact tail asymptotics}
\label{sec:tails}

We first construct the minimal solution of \eqref{eq:rde} on a marked
Galton--Watson tree. At each vertex, independently of all other
vertices, we draw a reproduction vector $\bigl(N,(B_i,A_i,V_i)_{1\leq i\leq N}\bigr)$ according to the distribution specified in \eqref{eq:rde}.
The vertex has $N$ children, and the marks $(B_i,A_i,V_i)$
are assigned to the edges connecting it to its children.

Let $\mathcal T$ denote the resulting tree. For $u\in\mathcal T$,
write $|u|$ for its depth and $u|k$ for its ancestor at depth $k$.
Index each edge by the child at its far end and put $X_u=B_u-A_u$.
Define the accumulated discounted workload along the path from
the root to $u$ by
\begin{equation}
  S_u=\sum_{k=1}^{|u|}
       X_{u|k}\prod_{j=1}^{k-1}V_{u|j},
  \qquad S_{\varnothing}=0.
  \label{eq:path-sum}
\end{equation}
The empty product is understood to equal one.

For $n\geq0$, let $W^{(n)}$ be the root workload obtained by
assigning zero workload to all vertices at depth $n$ and applying
the recursion upwards through the tree. Equivalently,
\begin{equation}
  W^{(n)}=\max_{\substack{u\in\mathcal T\\ |u|\leq n}}S_u.
  \label{eq:finite-tree-workload}
\end{equation}
To verify this identity, note that it holds for $n=0$.
Suppose it holds for depth $n$. At the root, the recursion gives
\[
  W^{(n+1)}
   =\max\left\{0,\max_{1\leq i\leq N}
       \bigl(X_i+V_iW_i^{(n)}\bigr)\right\},
\]
where $W_i^{(n)}$ is the corresponding workload in the subtree
rooted at child $i$. Since $V_i\geq0$, the maximum over paths
in each subtree can be multiplied by $V_i$ and extended by the
edge connecting that subtree to the root. This gives
\eqref{eq:finite-tree-workload} at depth $n+1$.

The representation implies that $W^{(n)}$ is nondecreasing in $n$.
Consequently, the limit
\[
  W=\lim_{n\to\infty}W^{(n)}
    =\sup_{u\in\mathcal T}S_u
\]
exists in $[0,\infty]$. We call $W$ the endogenous workload.
Under the finiteness condition established in
Proposition~\ref{prop:existence}, $W$ is finite almost surely.
Passing to the limit in the root recursion then shows that $W$
satisfies \eqref{eq:rde}. Moreover, monotonicity of the recursion
implies that its law is stochastically minimal among the
nonnegative solutions of \eqref{eq:rde}.

\subsection{Existence and the exponential parameter}
Put \(X=B-A\) and assume throughout this section that
\begin{equation}
  \E N\,\ed{e^{sX}}{V=1}<1
  \quad\text{for at least one }s\in(0,\mu).
  \label{eq:stability}
\end{equation}
The left side equals \(\E N\mu\,\ed{e^{-sA}}{V=1}/(\mu-s)\).
It is zero if \(\Prob(V=1)=0\). The condition may also hold when
\(\E N\,\Prob(V=1)\ge1\). The condition \eqref{eq:stability} implies almost-sure finiteness
and permits the finite-depth recursion to pass to the limit. The following result gives a sufficient criterion, without claiming that it characterizes all finite solutions.

\begin{proposition}
\label{prop:existence}
For each \(s\in(0,\mu)\) for which \eqref{eq:stability} holds, the increasing limit \(W\) is finite almost surely and \(\E e^{sW}<\infty\). It solves \eqref{eq:rde} and is stochastically minimal among the nonnegative solutions.
\end{proposition}
\begin{proof}
Fix \(s\in(0,\mu)\) satisfying \eqref{eq:stability}. By continuity of the expectation as \(v\uparrow1\), choose \(v\in(0,1)\) with \(c=\E N\,\ed{e^{sX}}{V>v}<1\). Let \(d=\E N\,\ed{e^{sX}}{V\le v}\) and \(M_n=\E e^{sW^{(n)}}\). Both \(c\) and \(d\) are finite because \(X\le B\) and \(s<\mu\). From the maximum representation and the independence of the subtrees,
\[
  M_{n+1}
  \le 1+\E N\,\E\!\left[e^{sX}\,
             \E[e^{sV W^{(n)}}\mid A,B,V]\right],
\]
where \(W^{(n)}\) on the right is an independent copy. For a fixed value of \(V\le v\), Jensen's inequality for the concave function \(z^V\) on \([0,\infty)\) yields \(\E e^{sV W^{(n)}}\le M_n^V\le M_n^v\). For \(V>v\) the bound is \(M_n\). Thus
\[
  M_{n+1}\le 1+cM_n+dM_n^v.
\]
All \(M_n\) are finite by induction from \(M_0=1\). Choose \(R\ge1\) so large that \(1+cR+dR^v\le R\), which is possible as \(v<1\) and \(c<1\). Then \(M_n\le R\) for all \(n\). Monotone convergence gives the desired bound for \(W\). Passing to the limit at the root of the common tree, where there are finitely many children almost surely, gives \eqref{eq:rde}. If a nonnegative law is fixed by the update, monotonicity of the distributional update gives stochastic domination of every iteration from zero, hence of \(W\).
\end{proof}

For \(0\le r<\mu\) define
\begin{equation}
 \Fcal_\infty(r)=\E N\mu\,\ed{e^{-(\mu-r)A}}{V=1}.
 \label{eq:F_infinity}
\end{equation}
If \(\Prob(V=1)=0\) set \(r_\star=0\). Otherwise define \(r_\star\) as the smallest root of \(\Fcal_\infty(r)=r\) on \((0,\mu)\). Set $\theta=\mu-r_\star$. To see that the root is well defined, note that \(\Fcal_\infty(0)>0\) when the unit atom is present, and that \eqref{eq:stability} is equivalent to \(\Fcal_\infty(r)<r\) somewhere in \((0,\mu)\). The function \(\Fcal_\infty(r)-r\) is convex and differentiable on \([0,\mu)\). At the first root its derivative is strictly negative, by comparison with the secant to a point where the function is negative. In both cases we can choose \(\epsilon\in(r_\star,\mu)\) so that
\begin{equation}
 \Fcal_\infty(\epsilon)<\epsilon,\qquad
 \Fcal_\infty'(\epsilon)<1.
 \label{eq:epsilon}
\end{equation}
If \(\Prob(V=1)>0\), \(\theta\) is the largest root in \((0,\mu)\) of \(\E N\,\ed{e^{sX}}{V=1}=1\). Proposition~\ref{prop:existence} gives \(\E e^{sW}<\infty\) for \(s<\theta\) sufficiently close to \(\theta\) and therefore for every \(0\le s<\theta\).

\subsection{Exact tail asymptotics}\label{exact}
For \(x>0\), on the event \(V>0\), write
\[
 L=V^{-1}-1,\qquad D_x=xL+A/V,\qquad
 \Fcal_x(r)=\E N\mu\,\ed{e^{-(\mu-r)D_x}}{V>0}.
\]
The quantities involving \(D_x\) and \(L\) inside expectations are taken as zero when restricted to \(V>0\) and \(V=0\) occurs. No evaluation of \(A/V\) is needed there.
For all sufficiently large \(x\), let \(r_x\) be the solution of
\begin{equation}
 r_x=\Fcal_x(r_x),\qquad 0\le r_x\le\epsilon.
 \label{eq:root}
\end{equation}
The solution is unique in this interval, is nonincreasing in \(x\), and converges to \(r_\star\). In particular, \eqref{eq:root} can be evaluated by scalar fixed-point iteration. Note that the determination of $r_x$
requires only the knowledge of $\mu$, $\E N$ and the
joint distribution of $(A,V)$, and does not involve
the unknown distribution of the workload $W$.

As will be shown, the solution $r_x$ of \eqref{eq:root} plays a crucial role in determining the correction to the
exponential decay of the workload tail. To see the connection,
write $b(x)=\mathbb P(B-A+VW>x)$ and
$g(x)=e^{\mu x}b(x)$. The exponential law of $B$ yields a
differential identity for $g$, and the proof below shows that
$g’(x)/g(x)$ differs from $r_x$ by an integrable function.
Consequently the integral of $r_x-r_\star$ determines the
correction to the leading exponential term. The constant in
the equivalent also depends on the workload law.
\begin{theorem}
\label{thm:tails}
Under \eqref{eq:stability}, there are \(x_0>0\), \(C\in(0,\infty)\), and \(c>0\) such that, as \(x\to\infty\),
\begin{equation}
 \Prob(W>x)=
 C \exp\!\left\{-\theta x+\int_{x_0}^x(r_y-r_\star)\,\dd y\right\}
 \left(1+O\bigl(r_x-r_\star+e^{-cx}\bigr)\right).
 \label{eq:exact}
\end{equation}
Thus the right-tail exponential rate is \(\theta\). Also
\(\E e^{sW}<\infty\) for \(0\le s<\theta\) and \(\E e^{sW}=\infty\) for \(s\ge\theta\). A pure exponential equivalent \(C_0e^{-\theta x}\), with \(0<C_0<\infty\), holds if and only if
\begin{equation}
 \ed{\frac{e^{-\theta(A/V+x_0 L)}}{L}}{0<V<1}<\infty.
 \label{eq:pure_criterion}
\end{equation}
If \(A\) and \(V\) are independent, \eqref{eq:pure_criterion} is equivalent to
\(\ed{V/(1-V)}{0<V<1}<\infty\).
\end{theorem}

\begin{proof}
The proof consists of five steps. The main idea is to
approximate the logarithmic derivative of a suitably
rescaled branch tail by the solution of the scalar
fixed-point equation \eqref{eq:root}. Of particular importance
is to show that the error arising from this approximation
is integrable, since this allows us to establish the
exact asymptotic equivalent in \eqref{eq:exact}.

\noindent\textit{Step 1: Existence and properties of the solution of \eqref{eq:root}.}

At each \(r<\mu\), \(\Fcal_x(r)\downarrow\Fcal_\infty(r)\) as \(x\to\infty\) by dominated convergence. Differentiation in \(r\) is valid locally on \([0,\mu)\), since \(z e^{-c z}\) is bounded for \(c>0\). The same convergence at \(r=\epsilon\) holds for the derivatives, with \(D_x e^{-(\mu-\epsilon)D_x}\) replacing the exponential. Hence, after increasing \(x_0\) if necessary, \(\Fcal_x(\epsilon)<\epsilon\) and \(\Fcal_x'(\epsilon)\le\rho<1\) for all \(x\ge x_0\). Since \(\Fcal_x\) is increasing and convex in \(r\), it maps \([0,\epsilon]\) into itself with Lipschitz constant \(\rho\). This proves uniqueness of \(r_x\) there. Monotonicity in \(x\) follows by fixed-point iteration, since \(\Fcal_x(r)\) decreases in \(x\). In addition,
\begin{equation}
 0\le \Fcal_x(r_\star)-r_\star
 \le r_x-r_\star
 \le \frac{\Fcal_x(r_\star)-r_\star}{1-\rho}.
 \label{eq:root-comparison}
\end{equation}
Indeed, iteration from \(r_\star\) is increasing, and
\(r_x-r_\star=(\Fcal_x(r_x)-\Fcal_x(r_\star))+(\Fcal_x(r_\star)-r_\star)\).
This also proves \(r_x\to r_\star\). Continuity of \(r_x\) follows from the continuity of \(\Fcal_x(r)\) in \(x\) and the uniform Lipschitz bound in \(r\).

\noindent\textit{Step 2. Derivation of a differential
equation for the rescaled branch tail.}

Set \(p(x)=\Prob(W>x)\), \(b(x)=\Prob(B-A+VW>x)\), with \(W\) an independent copy in this branch, and \(g(x)=e^{\mu x}b(x)\). Conditioning on \(N\) in \eqref{eq:rde} gives, for \(x\ge0\),
\begin{equation}
 p(x)=1-\E[(1-b(x))^N],\qquad
 \zeta(x)=\frac{p(x)}{\E N\ b(x)}.
 \label{eq:branch}
\end{equation}
Here \(b(x)>0\). For any \(0\le t\le1\) and integer \(n\ge0\), the union and pairwise union bounds give
\[
 0\le nt-\{1-(1-t)^n\}\le\min\{nt,(nt)^2/2\}\le (nt)^{1+\eta}.
\]
Averaging at \(t=b(x)\) yields
\begin{equation}
 \frac{\Prob(N\ge1)}{\E N}\le\zeta(x)\le1,\qquad
 0\le 1-\zeta(x)\le \frac{\E N^{1+\eta}}{\E N}\,b(x)^\eta.
 \label{eq:zeta-bound}
\end{equation}
For \(s\in(0,\theta)\), exponential Markov's inequality and the independence of \(W\) from the branch marks give
\[
 b(x)\le e^{-sx}\,\E e^{sX}\,\E e^{sW}.
\]
In particular \(1-\zeta(x)=O(e^{-s\eta x})\).

By the exponential law of \(B\),
\begin{equation}
 g(x)=\E\!\left[\min\{e^{\mu x},e^{\mu(VW-A)}\}\right],\qquad
 g'(x)=\mu e^{\mu x}\Prob(VW-A>x),\quad x>0 .
 \label{eq:g}
\end{equation}
To justify differentiation, the branch variable \(B-A+VW\) has a continuous distribution as \(B\) is independent and continuous. Equation~\eqref{eq:branch} implies that \(W\) has no positive atoms. Conditioning on \((A,V)\), and using \(A\ge0\), shows that \(VW-A\) has no positive atoms either. Dominated differentiation on compact positive \(x\)-intervals now gives \eqref{eq:g}, and the derivative is continuous. Conditioning again on \((A,V)\) in the derivative and applying \eqref{eq:branch} at \(x+D_x=(x+A)/V\) yields
\begin{equation}
 g'(x)=\E N\mu\,\ed{e^{-\mu D_x}\,g(x+D_x)\,\zeta(x+D_x)}{V>0}.
 \label{eq:advanced}
\end{equation}

\noindent\textit{Step 3. An upper bound for the
logarithmic derivative.}

Choose \(s<\theta\) with \(\mu-s<\epsilon\), so that \(g(x)=O(e^{(\mu-s)x})\). For each \(x\ge x_0\), \(e^{-\epsilon t}g(x+t)\) attains its maximum \(H_x\) over \(t\ge0\). It is positive and tends to zero as \(t\to\infty\). If its maximum were at \(t>0\), differentiability and \eqref{eq:advanced} would imply
\[
 \epsilon H_x=e^{-\epsilon t}g'(x+t)
 \le H_x\Fcal_{x+t}(\epsilon)\le H_x\Fcal_x(\epsilon)<\epsilon H_x,
\]
where the bound uses \(\zeta\le1\) and \(g(x+t+D_{x+t})\le H_x e^{\epsilon(t+D_{x+t})}\). Thus the maximum is attained at \(t=0\). With \(k(x)=g'(x)/g(x)\), we obtain \(0\le k(x)\le\Fcal_x(\epsilon)<\epsilon\).
In particular,
\begin{equation}
 k(x)=\E N\mu\,\ed{
  e^{-\mu D_x}\exp\!\left(\int_0^{D_x}k(x+u)\,\dd u\right)
  \zeta(x+D_x)}{V>0}.
 \label{eq:k}
\end{equation}
There is a useful stronger bound \(k(x)\le r_x\). Fix \(x\ge x_0\).
If \(k(y)\le h\) for every \(y\ge x\), then \eqref{eq:k} gives
\(k(y)\le \Fcal_y(h)\le\Fcal_x(h)\) for those \(y\). Starting at \(h=\epsilon\) and iterating this observation against the scalar map in \eqref{eq:root} gives the claim.

\noindent\textit{Step 4. Integrability of the difference
between $r_x$ and $k(x)$.}

Let \(d(x)=r_x-k(x)\ge0\), \(c_0=\mu-\epsilon\), and define
\[
 K(x,t)=\E N\mu\,\ed{e^{-c_0D_x}\ind_{\{t\le D_x\}}}{V>0},
 \qquad t\ge0 .
\]
In \eqref{eq:k} and \eqref{eq:root} the exponential corrections
\(\int_0^{D_x}k(x+u)\,\dd u\) and \(r_x D_x\) lie between zero and \(\epsilon D_x\). Apply the mean value theorem to the exponential, use \(r_x\ge r_{x+t}\ge k(x+t)\), and then apply Tonelli's theorem. For a finite constant \(C_1\) this gives
\begin{equation}
 0\le d(x)\le
 \int_0^\infty K(x,t)\{d(x+t)+r_x-r_{x+t}\}\,\dd t
 +C_1e^{-s\eta x}.
 \label{eq:d-ineq}
\end{equation}
The last term follows from \eqref{eq:zeta-bound}, because
\(\zeta(x+D_x)\ge1-O(e^{-s\eta x})\) and \(e^{-c_0D_x}\le1\).

We need a bound on the integral in \eqref{eq:d-ineq} uniform in \(x\). On the event \(\{V=1\}\), we have \(D_x=A\). On \(0<V<1\), for \(x\ge x_0\) and \(t\le D_x\),
\(e^{-c_0 D_x}\le e^{-c_0t/2}e^{-c_0 D_{x_0}/2}\).
Thus \(K(x,t)\le J(t)\), where
\[
 J(t)=\E N\mu\,\ed{e^{-c_0A}\ind_{\{t\le A\}}}{V=1}
      +\E N\mu\,\ed{e^{-c_0D_{x_0}/2}}{0<V<1}\,e^{-c_0t/2}.
\]
We can take \(x_0\) large enough to have \(j_0:=\int_0^\infty J(t)\,\dd t<1\).
Indeed, the first term integrates to \(\Fcal_\infty'(\epsilon)<1\) by
\eqref{eq:epsilon}, and the second term has integral tending to zero as \(x_0\to\infty\).
Also \(j_1:=\int_0^\infty tJ(t)\,\dd t<\infty\), since \(A^2e^{-c_0A}\) is bounded.

For \(x\ge x_0\), let \((\mathcal J f)(x)=\int_0^\infty J(t)f(x+t)\,\dd t\) and set
\[
 h(x)=\int_0^\infty J(t)(r_x-r_{x+t})\,\dd t+C_1e^{-s\eta x}.
\]
The function \(h\) is nonnegative and bounded. On every interval \([z,\infty)\) with \(z\ge x_0\), \(\mathcal J\) has operator norm at most \(j_0\) both in supremum norm and in \(L^1\). Moreover,
\[
 \int_z^\infty (r_x-r_{x+t})\,\dd x
  =\int_z^{z+t}(r_x-r_\star)\,\dd x\le t(r_z-r_\star),
\]
by telescoping over a finite interval and using \(r_x\to r_\star\).
It follows that \(\int_z^\infty h\le j_1(r_z-r_\star)+ C_1 e^{-s\eta z}/(s\eta)\).
From \eqref{eq:d-ineq}, \(d\le\mathcal J d+h\). Iteration is legitimate for bounded \(d\), and
\(\mathcal J^n d\to0\) uniformly since \(j_0<1\). Integrating the resulting upper series over \([z,\infty)\) gives the finite bound
\begin{equation}
 \int_z^\infty d(x)\,\dd x
 \le \frac{j_1(r_z-r_\star)+ C_1e^{-s\eta z}/(s\eta)}{1-j_0}.
 \label{eq:d-tail}
\end{equation}

\noindent\textit{Step 5. Derivation of the asymptotic
equivalent and characterization of the pure exponential
case.}

The identity
\(\log g(x)-\log g(x_0)=\int_{x_0}^x(r_y-d(y))\,\dd y\)
and \eqref{eq:branch} give \eqref{eq:exact}, with
\begin{equation}
 C=\E N g(x_0)
      \exp\!\left\{-r_\star x_0-\int_{x_0}^\infty d(y)\,\dd y\right\}.
 \label{eq:constant}
\end{equation}
This is finite and strictly positive. In fact the ratio of \(p(x)\) to the leading expression in \eqref{eq:exact} is \(\zeta(x)\exp(\int_x^\infty d(y)\,\dd y)\). This proves the claimed error estimate using \eqref{eq:zeta-bound} and \eqref{eq:d-tail}. Since \(r_x-r_\star\to0\), the correction in the exponent is \(o(x)\). Since it is nonnegative, the tail equivalent implies divergence of the exponential moment at \(\theta\) by the tail integral for \(\E e^{\theta W}\). Finiteness below \(\theta\) was proved above.

Finally \(\int_{x_0}^\infty(r_x-r_\star)\,\dd x\) is finite if and only if
\(\int_{x_0}^\infty(\Fcal_x(r_\star)-r_\star)\,\dd x\) is finite, by \eqref{eq:root-comparison}.
Use Tonelli's theorem on \(0<V<1\) and integrate \(e^{-\theta xL}\) in \(x\) to obtain the equivalent condition \eqref{eq:pure_criterion}. If this condition fails, the correction diverges to \(+\infty\). When \(A,V\) are independent, \(\E e^{-\theta A/V}\) is bounded away from zero as a function of \(V\in[1/2,1)\), and \(\exp(-\theta x_0L)\) is also bounded away from zero there. On \(0<V<1/2\), \(1/L\le1\). These observations prove the last claim.
\end{proof}

\begin{remark}
\label{rem:constant}
The rate function \(x\mapsto r_x\) involves no unknown workload law. One can approximate the multiplicative constant appearing in \eqref{eq:exact} by
\[
 C(x)=\E N\, b(x)\exp\!\left\{\theta x-\int_{x_0}^x(r_y-r_\star)\,\dd y\right\}.
\]
In fact \(C(x)=C\exp(\int_x^\infty d(y)\,\dd y)\) decreases to \(C\). The estimate \eqref{eq:d-tail} bounds its relative error. Equation~\eqref{eq:branch} or the iteration in Section~\ref{sec:numerics} can be used to compute \(b(x)\). The determination of the multiplicative constant still requires knowledge of the distribution of \(W\), as is common in tail equivalents for recursive distributions.
\end{remark}

\section{Explicit effects of coefficients near one}
\label{sec:endpoint}
In this section assume \(A\) and \(V\) are independent, and write
\(\AL(s)=\E e^{-sA}\) and \(\pi_1=\Prob(V=1)\). We use the notation \(L=V^{-1}-1\) on \(V>0\). Suppose
\begin{equation}
 H(t):=\Prob(0<L\le t,\ 0<V<1)
       =c_V t^\beta+O(t^{\beta+\delta}),\qquad t\downarrow0,
 \label{eq:endpoint-law}
\end{equation}
where \(c_V,\beta,\delta>0\). Equation~\eqref{eq:endpoint-law} describes the unconditional mass of coefficients strictly below one. It leaves the atom at one separate. If \(H\) is replaced by the corresponding condition on \(1-V\), the leading constant is unchanged and the relative error order is at least \(\bar\delta:=\min(\delta,1)\). Set
\begin{equation}
 \begin{split}
 D&=1-\Fcal_\infty'(r_\star)
   =1-\E N\mu \pi_1\E[Ae^{-\theta A}]>0,\\
 \mathcal C(s)&=\E N\mu c_V\Gamma(1+\beta)s^{-\beta}\AL(s),
 \qquad
 \kappa=\frac{\mathcal C(\theta)}D .
 \end{split}
 \label{eq:kappa}
\end{equation}

The correction in Theorem \ref{thm:tails} is implicit through $r_x$.
Under independence of $A$ and $V$, the behavior of the
distribution of $V$ near one gives an expansion for
$r_x-r_\star$. The exponent $\beta$ in \eqref{eq:endpoint-law} determines
whether its integral converges, grows logarithmically, or
grows as a power of the threshold. This leads to the
different tail forms in the following theorem.
\begin{theorem}
\label{thm:endpoint}
Assume \eqref{eq:stability} and \eqref{eq:endpoint-law}. Then
\begin{equation}
 r_x-r_\star=\kappa x^{-\beta}
               +O\!\left(x^{-2\beta}+x^{-\beta-\bar\delta}\right).
 \label{eq:root-expansion}
\end{equation}
Consequently the tail has the following forms, where each constant denoted by \(C_0\) is finite and strictly positive.
\begin{enumerate}
\item If \(\beta>1\), then \(p(x)\sim C_0e^{-\theta x}\).
\item If \(\beta=1\), then \(p(x)\sim C_0 x^\kappa e^{-\theta x}\).
\item If \(0<\beta<1\), then
\begin{equation}
 \log\{e^{\theta x}p(x)\}\sim \frac{\kappa}{1-\beta}\,x^{1-\beta}.
 \label{eq:log-expansion}
\end{equation}
If \(\beta>1/2\) and \(\beta+\bar\delta>1\), this strengthens to
\[
 p(x)\sim C_0\exp\!\left\{-\theta x+\frac{\kappa}{1-\beta}\,x^{1-\beta}\right\}.
\]
\end{enumerate}
More generally, if \(\beta+\bar\delta>1\), all the terms needed for an exact equivalent are given as follows. In a neighborhood of \(w=0\) define the analytic functions
\[
 H_0(w)=1-\frac{\Fcal_\infty(r_\star+w)-r_\star}{w},\qquad
 \psi(w)=\frac{\mathcal C(\theta-w)}{H_0(w)},
\]
with \(H_0(0)=D\). Put
\begin{equation}
 d_j=\left.\frac1{j!}\frac{\dd^{\,j-1}}{\dd w^{\,j-1}}\psi(w)^j\right|_{w=0},
 \qquad j\ge1.
 \label{eq:lagrange}
\end{equation}
In particular \(d_1=\kappa\). With \(d_{\mathrm{log}}=d_j\) if there is an integer \(j\ge1\) with \(j\beta=1\), and zero otherwise,
\begin{equation}
 p(x)\sim C_0\,x^{d_{\mathrm{log}}}
       \exp\!\left\{-\theta x+
           \sum_{\substack{j\ge1\\ j\beta<1}}
              \frac{d_j}{1-j\beta}\,x^{1-j\beta}\right\}.
 \label{eq:all_orders}
\end{equation}
The sum in \eqref{eq:all_orders} is finite, and it is zero when \(\beta\ge1\).
\end{theorem}

\begin{proof}
For \(r\in[0,\epsilon]\) put \(s=\mu-r\in[\mu-\epsilon,\mu]\).
Since \(A/V=A(1+L)\) on \(V>0\), independence gives
\begin{equation}
 \Fcal_x(r)-\Fcal_\infty(r)
 =\E N\,\mu\int_0^\infty e^{-sxt}\AL(s(1+t))\,\dd H(t).
 \label{eq:laplace_endpoint}
\end{equation}
Integration by parts in the Laplace--Stieltjes integral gives
\[
 \int_0^\infty e^{-sxt}\,\dd H(t)
 =sx\int_0^\infty e^{-sxt}H(t)\,\dd t
 =c_V\Gamma(1+\beta)(sx)^{-\beta}
       +O(x^{-\beta-\delta}),
\]
uniformly in \(s\in[\mu-\epsilon,\mu]\). For the second equality, apply \eqref{eq:endpoint-law} up to a fixed small \(t_0>0\), integrate its leading term and remainder explicitly, and use the exponential bound on \([t_0,\infty)\). The derivative \(|\AL'(u)|\) is bounded for \(u\ge\mu-\epsilon>0\), since \(A e^{-(\mu-\epsilon)A}\) is bounded. Thus replacing \(\AL(s(1+t))\) by \(\AL(s)\) incurs an error of order at most \(\int_0^\infty t e^{-sxt}\,\dd H(t)=O(x^{-\beta-1})\). This last bound follows from \(t e^{-sxt}\le Cx^{-1}e^{-sxt/2}\) and the preceding Laplace bound at \(sx/2\). Hence, uniformly for \(r\in[0,\epsilon]\),
\begin{equation}
 \Fcal_x(r)=\Fcal_\infty(r)+x^{-\beta}\mathcal C(\mu-r)
                           +O(x^{-\beta-\bar\delta}).
 \label{eq:Fexp}
\end{equation}
By \eqref{eq:root-comparison}, \(r_x-r_\star=O(x^{-\beta})\). Taylor expansion of
\(\Fcal_\infty(r_x)\) at \(r_\star\) and of \(\mathcal C(\mu-r_x)\) at \(\theta\) shows that the root equation and \eqref{eq:Fexp} give
\[
 D(r_x-r_\star)=x^{-\beta}\mathcal C(\theta)
             +O\!\left(x^{-2\beta}+x^{-\beta-\bar\delta}\right).
\]
This proves \eqref{eq:root-expansion}. Integrating it in \eqref{eq:exact} proves all three assertions preceding \eqref{eq:lagrange}. In the case \(0<\beta<1\), integrating a remainder \(o(x^{-\beta})\) gives \(o(x^{1-\beta})\). If the two error terms in
\eqref{eq:root-expansion} are integrable, their integrals contribute to the multiplicative constant.

For \eqref{eq:all_orders}, \(\AL(s)\) is analytic for \(\Ree s>0\), and \(s^{-\beta}\) is analytic near \(\theta>0\). Thus \(\psi\) is analytic near zero, since \(H_0(0)>0\). Let \(u(z)\) be the local analytic solution of \(u=z\psi(u)\) with \(u(0)=0\), given by the implicit function theorem. By the Lagrange inversion formula its Taylor coefficients are \eqref{eq:lagrange}. Equivalently, \(r_\star+u(z)\) satisfies
\[
 r_\star+u(z)=\Fcal_\infty(r_\star+u(z))+z\,\mathcal C(\theta-u(z)).
\]
For \(z=x^{-\beta}\) and large \(x\), the last right-hand map, as a function of its \(r\)-argument, has absolute derivative bounded by a constant strictly below one in a fixed small neighborhood of \(r_\star\). This follows from
\(\Fcal_\infty'(r_\star)<1\) and boundedness of \(\mathcal C'\) there. Both \(r_x\) and \(r_\star+u(x^{-\beta})\) eventually lie in that neighborhood. Subtract the last display from \eqref{eq:Fexp} evaluated at \(r_x\) and use the derivative bound. It gives
\[
 r_x-r_\star=u(x^{-\beta})+O(x^{-\beta-\bar\delta}).
\]
Let \(J_\beta=\lfloor1/\beta\rfloor\). Expanding \(u\) through degree \(J_\beta\) leaves a remainder \(O(x^{-(J_\beta+1)\beta})\); this also covers \(J_\beta=0\) with an empty sum. Both remainders are integrable when \(\beta+\bar\delta>1\). Integrate each retained Taylor term in \eqref{eq:exact}. The terms with \(j\beta<1\) give the powers in its exponent, the term with \(j\beta=1\) gives \(d_j\log x\), and the integrable errors change the positive constant. This proves \eqref{eq:all_orders}.
\end{proof}

Theorem~\ref{thm:endpoint} shows that the behavior of the multiplier distribution
near one determines the form of the correction to the leading
exponential decay. The exponent $\beta$ in \eqref{eq:endpoint-law} measures the rate
at which the probability mass of multipliers strictly below one
accumulates near one. When $\beta>1$, this mass decreases sufficiently
rapidly for the correction to be integrable, and the stationary tail
admits a pure exponential equivalent. At the boundary $\beta=1$,
the correction accumulates logarithmically, producing the polynomial
factor $x^\kappa$. For $0<\beta<1$, the accumulated correction grows
on the scale $x^{1-\beta}$, yielding
\[
  \log\{e^{\theta x}p(x)\}
  \sim \frac{\kappa}{1-\beta}x^{1-\beta}.
\]
Thus, a sufficiently large concentration of multipliers near one
produces a stretched-exponential correction. Under the additional
regularity conditions in \eqref{eq:all_orders}, further terms may contribute to
the asymptotic equivalent, including a polynomial factor when
$j\beta=1$ for some integer $j\geq1$. These regimes illustrate how
the distribution of $V$ near one influences the tail beyond its
exponential decay rate.
\subsection{Specializations and the additive case}
We now focus on some special cases regarding the random coefficients.
\begin{corollary}
\label{cor:examples}
Assume \(A\) and \(V\) are independent.
\begin{enumerate}
\item For \(V\equiv a\in(0,1)\),
\begin{equation}
 \Prob(W_a>x)\sim
 \E N\,\AL(\mu)\,\E e^{\mu aW_a}\,e^{-\mu x}.
 \label{eq:const_tail}
\end{equation}
\item For \(V\) uniform on \((0,1)\),
\begin{equation}
 \Prob(W_U>x)\sim C_U x^{\E N\,\AL(\mu)}e^{-\mu x},
 \qquad 0<C_U<\infty .
 \label{eq:unif_tail}
\end{equation}
In particular, for \(N\equiv m\) and \(A\) exponential of rate \(\lambda\), the power is \(m\lambda/(\lambda+\mu)\).
\item For \(V\sim\operatorname{Beta}(1,1/2)\), set
\[
 \kappa=\E N\sqrt{\mu}\,\Gamma(3/2)\AL(\mu),\qquad
 \xi=\kappa^2\left(\frac1{2\mu}+\frac{\E[A e^{-\mu A}]}{\AL(\mu)}\right).
\]
Then \(\Prob(W>x)\sim C_0 x^\xi\exp(-\mu x+2\kappa\sqrt{x})\).
\end{enumerate}
\end{corollary}
\begin{proof}
None of these laws has a unit atom, so \(\theta=\mu\). For \(V=a\), \(\E e^{\mu aW_a}<\infty\) by Proposition~\ref{prop:existence} and \(a<1\). In \eqref{eq:g}, the increasing integrand converges to \(e^{\mu(aW_a-A)}\), which has finite expectation. Use \eqref{eq:branch} and \(\zeta(x)\to1\) to deduce \eqref{eq:const_tail}. For the uniform \(V\), \(H(t)=t/(1+t)\) in \eqref{eq:endpoint-law}, so \(\beta=c_V=1\) and \(\bar\delta=1\). This gives \eqref{eq:unif_tail}. For \(\operatorname{Beta}(1,\beta)\) in general, \(H(t)=(t/(1+t))^\beta\), so \(c_V=1\), \(\bar\delta=1\). At \(\beta=1/2\), \(H_0\equiv1\) in the definition of \(\psi\), and \eqref{eq:lagrange} gives
\(d_2=\psi(0)\psi'(0)=\xi\). Apply \eqref{eq:all_orders}.
\end{proof}

\begin{example}[A unit atom with no strict moment contraction]
\label{ex:unit}
Take \(N\equiv2\), \(\mu=1\), \(A\equiv4\), and \(V\) equal to one with probability \(3/4\) and otherwise uniform on \((0,1)\). Then
\[
 2\E V^q\ge \tfrac32>1 \quad(q>0),\qquad
 2\,\ed{e^{(B-4)/2}}{V=1}=3e^{-2}<1.
\]
The workload is finite by Proposition~\ref{prop:existence}.
The upper root of \(\tfrac32 e^{-4\theta}/(1-\theta)=1\) is
\(\theta\approx0.968885342\). The continuous part has \(c_V=1/4\), \(\beta=1\), and \(\bar\delta=1\). The tail has the form \(C_0x^\kappa e^{-\theta x}\), where
\[
 \kappa=\frac{(1/2)e^{-4\theta}}{\theta[1-4(1-\theta)]}.
\]
Thus the atom at one changes the exponential rate, while the near-unit continuous component produces a polynomial correction.

It is worth pointing out that, if the uniform component
of the distribution of $V$ is replaced by a point mass
at $1/2$, the exponential decay rate $\theta$ remains
unchanged. However, in the latter case, condition \eqref{eq:pure_criterion}
is satisfied, and as a result, the polynomial correction
disappears. Thus, although the two models have the same
exponential decay rate, the ratio of their corresponding
tail probabilities tends to infinity as $x\to\infty$.

We further note that, upon replacing $A\equiv4$ by
$A\equiv5/2$, condition \eqref{eq:stability} is still satisfied, since
\[
 \inf_{0<s<1}
 \frac{3e^{-5s/2}}{2(1-s)}
 =\frac{15}{4}e^{-3/2}<1,
\]
whereas
\[
 \inf_{0<s<1}
 \E N\,\E e^{s(B-A)}
 =5e^{-3/2}>1.
\]
Consequently, Proposition~\ref{prop:existence} establishes the finiteness
of the endogenous workload even in cases where both the
usual moment contraction condition and the corresponding
exponential moment condition for the additive recursion
fail.
\end{example}

\begin{remark}
\label{rem:additive}
For \(V\equiv1\), the strict unit condition is \(\E N\,\E e^{s(B-A)}<1\) at some \(s\in(0,\mu)\), and \(\Fcal_x=\Fcal_\infty\). Theorem~\ref{thm:tails} gives
\(\Prob(W_1>x)\sim C_0 e^{-\theta x}\), with \(\theta\) the upper root of
\(\E N\,\E e^{\theta(B-A)}=1\). The leading asymptotic equivalent is consistent with
the results in \cite[Theorem~3.4]{JelenkovicOlvera2015} and, under
the corresponding common assumptions, with those in \cite[Theorem~2]{OlveraRuiz2021}. Moreover, the
exponential assumption on $B$ allows us to obtain
an exponentially decreasing relative error in the
above approximation. We point out that the present
analysis concerns the distributional equation itself
and does not address the convergence of a finite
system of parallel queues to the limiting recursion
studied in~\cite{OlveraRuiz2021}. With a positive unit atom, the analysis presupposes a strict inequality in \eqref{eq:stability}. It does not cover the critical case where the root is tangent, or multipliers greater than one.
\end{remark}

\begin{remark}
\label{rem:offspring}
For the leading equivalent and the full conclusion of Theorem~\ref{thm:crossover} below, the assumption \(\E N^{1+\eta}<\infty\) can be replaced by \(\E[N\log(1+N)]<\infty\).
To see this, use the sharper first inequality in the bound before
\eqref{eq:zeta-bound}. If \(b(x)\le K_0e^{-sx}\), it gives
\[
 1-\zeta(x)\le \omega(x):=\frac{1}{\E N}
             \E[N\min(1,K_0Ne^{-sx})].
\]
This bound is decreasing to zero and is integrable. Indeed,
\(\int_0^\infty\min(1,z e^{-sx})\,\dd x=z/s\) for \(0\le z\le1\) and
\((1+\log z)/s\) for \(z>1\), so Tonelli's theorem gives the conclusion.
Replace \(C_1 e^{-s\eta x}\) in \eqref{eq:d-ineq} by \(\E N\mu\,\omega(x)\).
The argument leading to \eqref{eq:d-tail} still gives \(\int d<\infty\), with an integrated \(\omega\) as the remainder in place of its exponential term. In
Theorem~\ref{thm:crossover} the same \(\omega\) can be used uniformly in \(a\), since \(W_a\le W_1\) on the common tree. It replaces the last term of
\eqref{eq:cross-local} and remains integrable. The stronger moment assumption in the main statement makes the tail error in \eqref{eq:exact} explicit.
\end{remark}

\section{The transition as the discount vanishes}
\label{sec:crossover}
In this section, we investigate the transition from the
multiplicative to the additive higher-order Lindley recursion.
To achieve this task, we assume that $V\equiv a$, $a\in(0,1]$, keeping
the distributions of $N$, $B$ and $A$ fixed, and denote by
$W_a$ the corresponding endogenous workload. Throughout this
section, we assume that
\begin{equation}
 \E N\,\frac{\mu}{\mu-s}\widehat A(s)<1
 \quad\text{for some }s\in(0,\mu).
 \label{eq:additive-stability}
\end{equation}
In particular, the latter condition ensures the finiteness
of the endogenous workload associated with the additive
recursion.

Recall from Corollary~\ref{cor:examples} that, for each fixed $a\in(0,1)$,
\[
 \mathbb P(W_a>x)\sim C_a e^{-\mu x},\qquad x\to\infty,
\]
whereas, from Remark~\ref{rem:additive},
\[
 \mathbb P(W_1>x)\sim C_0e^{-\theta_1 x},\qquad x\to\infty,
\]
with $\theta_1<\mu$. On the other hand, as will be shown
below, a construction on the same marked tree yields
$W_a\uparrow W_1$ almost surely as $a\uparrow1$.
Consequently, although the corresponding workloads converge
almost surely, their exponential decay rates exhibit a
discontinuity at $a=1$. More precisely,
\[
 \lim_{a\uparrow1}\lim_{x\to\infty}
 -\frac{1}{x}\log\mathbb P(W_a>x)=\mu,
 \qquad
 \lim_{x\to\infty}\lim_{a\uparrow1}
 -\frac{1}{x}\log\mathbb P(W_a>x)=\theta_1.
\]
It is therefore of interest to investigate how the tail
behaviour of $W_a$ changes when $a$ approaches one and,
simultaneously, the threshold $x$ tends to infinity.

To investigate the above limiting behaviour, we first
observe that, in the case where $V\equiv a$, the random
variable $D_x$ introduced in Section~\ref{exact} reduces to
\[
 D_x=\frac{x+A}{a}-x
     =\ell_a x+\frac{A}{a},
 \qquad \ell_a=a^{-1}-1.
\]
It is readily seen that, as $a\uparrow1$ and
$\ell_a x\to y$, $y\geq0$, $D_x$ converges almost surely
to $A+y$. The latter observation motivates the
consideration of an auxiliary additive higher-order
Lindley recursion, in which the random variable $A$
is replaced by $A+y$.

Accordingly, for each $y\geq0$, let $\vartheta(y)$ denote
the largest solution in $(0,\mu)$ of
\begin{equation}
 \E N\,\frac{\mu}{\mu-\vartheta(y)}
 \widehat A(\vartheta(y))
 e^{-\vartheta(y)y}=1.
 \label{eq:local_theta}
\end{equation}
Note that $\vartheta(0)=\theta_1$, while
$\vartheta(y)\uparrow\mu$ as $y\to\infty$.

We are now in a position to state the main result of
this section, which provides a uniform estimate for the
logarithm of the tail distribution of $W_a$. As a
by-product, we also obtain the asymptotic behaviour
of $\log C_a$ as $a\uparrow1$.

\begin{theorem}
\label{thm:crossover}
Put \(\ell_a=a^{-1}-1\) for \(0<a<1\). There is a finite \(K\), independent of \(a\) and \(x\), such that
\begin{equation}
 \left|\log\Prob(W_a>x)+\int_0^x\vartheta(\ell_a u)\,\dd u\right|
 \le K,\qquad x\ge0,\quad 0<a<1 .
 \label{eq:uniform-cross}
\end{equation}
In particular, with \(I(y)=\int_0^y\vartheta(u)\,\dd u\),
\begin{equation}
 \sup_{y\ge0}\left|-\ell_a\log\Prob(W_a>y/\ell_a)-I(y)\right|
 \le K\ell_a .
 \label{eq:crossover-rate}
\end{equation}
Write \(C_a=\lim_{x\to\infty}e^{\mu x}\Prob(W_a>x)\), as in
\eqref{eq:const_tail}. Then
\begin{equation}
 \left|\log C_a-\frac{J_\star}{\ell_a}\right|\le K,\qquad
 J_\star=\int_0^\infty[\mu-\vartheta(u)]\,\dd u\in(0,\infty).
 \label{eq:amplitude}
\end{equation}
\end{theorem}

\begin{proof}
The proof consists of three steps. We first establish
some uniform estimates for the solutions of the scalar
equations associated with the discounted and additive
models. We then exploit the arguments employed in the
proof of Theorem~\ref{thm:tails} to obtain a bound, uniform in $a$,
for the error arising from the approximation of the
logarithmic derivative. Finally, we combine these
estimates to establish \eqref{eq:uniform-cross}-\eqref{eq:amplitude}.

\noindent
\textit{Step 1: Uniform estimates for the solutions of the associated scalar equations.}

Use the common marked tree and note that
\(W_a^{(n)}\le W_1^{(n)}\) for \(a\le1\) by induction.
At each finite depth the update is continuous in \(a\), and monotonicity gives \(W_a\uparrow W_1\) as \(a\uparrow1\) by interchanging the supremum over depths and the supremum over \(a<1\). This gives an exponential moment bound for \(W_a\) uniform in \(a\in(0,1]\) at any \(s<\theta_1\).

Let \(\Fcal^{\rm add}(r)=\E N\mu\AL(\mu-r)\) and choose \(0<\epsilon<\mu\) as in \eqref{eq:epsilon} for the additive case, so
\(\Delta=\epsilon-\Fcal^{\rm add}(\epsilon)>0\) and \(\epsilon>\mu-\theta_1\).
For \(0<a\le1\), \(y\ge0\), define
\[
 F_a(y,r)=\E N\mu e^{-(\mu-r)y}\AL((\mu-r)/a),\qquad 0\le r\le\epsilon .
\]
It is a convex increasing function of \(r\), satisfies \(F_a(y,0)>0\), and obeys \(F_a(y,\epsilon)\le\Fcal^{\rm add}(\epsilon)=\epsilon-\Delta\). Let \(R_a(y)\in(0,\epsilon)\) solve \(R_a(y)=F_a(y,R_a(y))\). Existence and uniqueness in this interval follow by convexity and the strict inequalities at its endpoints. Convexity also bounds the derivative in \(r\) at the root by the secant to \(\epsilon\), so
\begin{equation}
 \partial_r F_a(y,R_a(y))\le 1-\Delta/(\epsilon-R_a(y))
                        \le \rho_1:=1-\Delta/\epsilon<1.
 \label{eq:derivative-uniform}
\end{equation}
By monotonicity in \(r\), with \(c_0=\mu-\epsilon>0\),
\(R_a(y)\le F_a(y,\epsilon)\le \epsilon e^{-c_0 y}\).
The implicit function theorem and differentiation in \(y\) give
\[
 R_a'(y)=
 -\frac{(\mu-R_a(y))R_a(y)}{1-\partial_r F_a(y,R_a(y))}.
\]
Consequently, $R_a(y)$ is decreasing in $y$ and
$|R_a'(y)|\leq C_2e^{-c_0y}$, uniformly in $(a,y)$.
Moreover, setting $a=1$ and $r=\mu-\vartheta(y)$
in the fixed-point equation $r=F_1(y,r)$, we readily
obtain \eqref{eq:local_theta}. Since the smallest root
in $r$ corresponds to the largest root in $\vartheta(y)$,
we conclude that
\[
 R_1(y)=\mu-\vartheta(y).
\]

Since \(F_a(y,r)\le F_1(y,r)\) and both maps are increasing, \(R_a(y)\le R_1(y)\).
The derivative of \(F_1(y,\cdot)\) is bounded by \(\rho_1\) between these two roots, by
\eqref{eq:derivative-uniform}. Also \(|\AL'(s)|\) is bounded for \(s\ge c_0\).
Subtracting their root equations and applying these two estimates gives, with a constant uniform in \(a<1\),
\begin{equation}
 0\le R_1(y)-R_a(y)\le C_3 \ell_a e^{-c_0 y}.
 \label{eq:roots-close}
\end{equation}
To see this, observe that, for $r=R_a(y)$,
\[
\begin{aligned}
0 &\leq F_1(y,r)-F_a(y,r)= \E N\,\mu e^{-(\mu-r)y}
  \left[
  \widehat A(\mu-r)
  -\widehat A\left(\frac{\mu-r}{a}\right)
  \right]\\
  &\leq C e^{-c_0y}(\mu-r)\ell_a,
\end{aligned}
\]
where the last inequality follows from the mean value
theorem and the boundedness of $|\widehat A'(s)|$
for $s\geq c_0$.
Moreover, by \eqref{eq:derivative-uniform} and the convexity of $F_1(y,\cdot)$,
\[
0\leq F_1(y,R_1(y))-F_1(y,R_a(y))
\leq \rho_1\bigl(R_1(y)-R_a(y)\bigr).
\]
Combining the above inequalities and recalling that
$\rho_1<1$, we obtain \eqref{eq:roots-close}.

\noindent
\textit{Step 2. Uniform estimation of the error in the approximation of the logarithmic derivative.}

Use the same notation as in the proof of Theorem~\ref{thm:tails} with a subscript \(a\). Now \(D_{a,x}=\ell_a x+A/a\), so the small root in \eqref{eq:root} is \(r_{a,x}=R_a(\ell_a x)\) for every \(x>0\). The bound on \(W_a\) from \(W_1\) gives \(1-\zeta_a(x)\le C e^{-s\eta x}\) for some \(s<\theta_1\) with \(\mu-s<\epsilon\), uniformly in \(a\). Apply the maximum argument for \(e^{-\epsilon t}g_a(x+t)\) from the proof of Theorem~\ref{thm:tails}. It applies on all \(x>0\), since \(F_a(\ell_a x,\epsilon)\le\epsilon-\Delta\). The subsequent monotone iteration gives \(0\le k_a(x)\le r_{a,x}\). In this argument strict contraction of \(F_a(y,\cdot)\) over the whole interval is unnecessary. Iteration from \(\epsilon\) decreases to the unique root, since the map is increasing, takes \(\epsilon\) to a smaller value, and is continuous.

Set \(d_a(x)=r_{a,x}-k_a(x)\). The calculation giving \eqref{eq:d-ineq} now uses the sharper bound \(r_{a,x}\) in place of \(\epsilon\), since
\(\int_0^{D_{a,x}}k_a(x+t)\,\dd t\le r_{a,x}D_{a,x}\).
With
\[
 K_a(x,t)=\E N\mu\,\E\!\left[
      e^{-(\mu-r_{a,x})D_{a,x}}\ind_{\{t\le D_{a,x}\}}\right]
\]
it gives
\[
 0\le d_a(x)\le
 \int_0^\infty K_a(x,t)\{d_a(x+t)+r_{a,x}-r_{a,x+t}\}\,\dd t
 +C_4 e^{-s\eta x}.
\]
Integrating the above kernel with respect to \(t\), we obtain \(\partial_r F_a(\ell_a x,r_{a,x})\le\rho_1<1\), uniformly in \(a,x\). Its first moment in \(t\) is uniformly bounded because it is at most
\(\tfrac12\E N\,\mu\sup_{z\ge0}z^2e^{-c_0 z}\).
The derivative bound for \(R_a\) gives
\(0\le r_{a,x}-r_{a,x+t}\le C_2\ell_a t e^{-c_0\ell_a x}\).
Taking the supremum of the last inequality for \(d_a\) over all arguments at least \(x\), with \(d_a\) bounded by \(\epsilon\), yields
\begin{equation}
 0\le d_a(x)\le C_5\{\ell_a e^{-c_0\ell_a x}+e^{-s\eta x}\}.
 \label{eq:cross-local}
\end{equation}
Indeed, the supremum on the right enters with coefficient at most \(\rho_1\), and both terms on the right-hand side are decreasing functions of \(x\). In particular, \(\int_0^\infty d_a(x)\,\dd x\) is bounded uniformly in \(a\).

\noindent
\textit{Step 3. Asymptotic behaviour of the
workload tail and the associated multiplicative
constant.}

From \(\AL(\mu)\le g_a(0)\le1\) by \eqref{eq:g} and
\(\frac{\Prob(N\ge1)}{\E N}\le\zeta_a(x)\le1\), the log representation
\[
 \log\Prob(W_a>x)
 =\log\E N+\log g_a(0)+\log\zeta_a(x)
   -\mu x+\int_0^x\{r_{a,u}-d_a(u)\}\,\dd u
\]
has its three constant or bounded terms uniformly bounded in absolute value. Integrating from zero is justified by continuity of \(g_a\) there and boundedness of \(k_a\) on \((0,1]\). The integral of \(d_a\) is bounded by \eqref{eq:cross-local}. Also
\(\int_0^\infty |r_{a,u}-R_1(\ell_a u)|\,\dd u\) is bounded uniformly by \eqref{eq:roots-close}, after the change of variables \(y=\ell_a u\). We obtain \eqref{eq:uniform-cross} and hence \eqref{eq:crossover-rate}.
The integral \(J_\star=\int_0^\infty R_1(y)\,\dd y\) is finite by the exponential bound on \(R_1\), and is positive since \(R_1(0)>0\). For each \(a<1\), Corollary~\ref{cor:examples} gives the finite positive limit \(C_a\).
Take \(x\to\infty\) in \eqref{eq:uniform-cross} after writing its integral as
\(\mu x-\ell_a^{-1}\int_0^{\ell_a x} R_1(y)\,\dd y\). This proves \eqref{eq:amplitude}.
\end{proof}

\begin{remark}
Theorem~\ref{thm:crossover} quantifies the transition between the discounted
and additive regimes. For each fixed $a\in(0,1)$, the ultimate
decay rate of the workload tail is $\mu$, whereas the additive
model at $a=1$ has decay rate $\theta_1<\mu$. The difference becomes
visible on the threshold scale
\[
  x=\frac{y}{\ell_a},
  \qquad
  \ell_a=a^{-1}-1\sim 1-a,
\]
as $a\uparrow1$. In particular,~\eqref{eq:crossover-rate} gives
\[
  -\ell_a\log\mathbb P(W_a>y/\ell_a)
  \longrightarrow I(y)
  =\int_0^y\vartheta(u)\,\mathrm{d}u,
\]
uniformly for $y\geq0$. The derivative
$I'(y)=\vartheta(y)$ increases from $\theta_1$ to $\mu$,
describing the change in the local rate of decay on this
scale. The estimate also explains the growth of the tail
constant $C_a$ in~\eqref{eq:const_tail}. Indeed,~\eqref{eq:amplitude} yields
\[
  \log C_a=\frac{J_\star}{\ell_a}+O(1),
  \qquad a\uparrow1.
\]
Consequently, the prefactor grows exponentially in
$(1-a)^{-1}$ as the additive boundary is approached. This growth
accounts for the nonuniformity of the fixed-$a$ tail equivalent
near $a=1$ and explains why the limits $a\uparrow1$ and
$x\to\infty$ give different exponential decay rates when taken
in opposite orders.

When \(A\equiv A_0\), inversion of \(R_1(y)=\E N\,\mu e^{-(\mu-R_1(y))(A_0+y)}\) yields the convenient expression
\[
 J_\star=\int_0^{\mu-\theta_1}
       \left[\frac{\log(\E N\,\mu/r)}{\mu-r}-A_0\right]\dd r .
\]
Indeed, for \(0<r<\mu-\theta_1\), the bracket is the length of the interval
\(\{y\ge0:R_1(y)>r\}\), and the identity follows by the layer-cake integral.

\end{remark}

Theorem~\ref{thm:crossover} describes the transition of the exponential decay rate on the
scale $\ell_a^{-1}$. A related question is how large the threshold can be
if the additive tail is to provide an accurate relative approximation to
the discounted tail. The following result shows that the relevant scale
for this question is $\ell_a^{-1/2}$.

\begin{corollary}\label{cor:additive-ratio}
Under the assumptions of Theorem~\ref{thm:crossover}, put $p_a(x)=\mathbb P(W_a>x)$ for
$0<a\leq 1$ and $\ell_a=a^{-1}-1$ for $a<1$. As $a\uparrow1$, let
$x_a\to\infty$. If $\ell_a x_a\to0$, then
\[
 \frac{p_a(x_a)}{p_1(x_a)}
 \sim \exp\left\{-\int_0^{x_a}
              [\vartheta(\ell_a u)-\theta_1]\,du\right\}.
\]
In particular, whenever $\sqrt{\ell_a}\,x_a\to z\in[0,\infty]$,
\[
 \frac{p_a(x_a)}{p_1(x_a)}\longrightarrow
 \exp\left\{-\frac{\vartheta'(0)}{2}z^2\right\},
 \qquad
 \vartheta'(0)=
 \frac{\theta_1(\mu-\theta_1)}
 {1-\partial_r F_1(0,\mu-\theta_1)}>0,
\]
where the limit is understood to be zero for $z=\infty$.
\end{corollary}

\begin{proof}
Write $I_a(x)=\int_0^x\vartheta(\ell_a u)\,du$ and
$H_a(x)=\log p_a(x)+I_a(x)$, with $\ell_1=0$.
For $x\ge T>0$, the logarithmic representation in the proof of
Theorem~\ref{thm:crossover} gives
\[
 H_a(x)-H_a(T)
 =\log\frac{\zeta_a(x)}{\zeta_a(T)}
 -\int_T^x\left[R_1(\ell_a u)-R_a(\ell_a u)+d_a(u)\right]du .
\]
By \eqref{eq:zeta-bound} and the uniform exponential moment bound, the logarithmic
term is $O(e^{-cT})$ for some $c>0$, uniformly in $a$ and $x\ge T$
for all sufficiently large $T$. Thus, \eqref{eq:roots-close}, \eqref{eq:cross-local} yield
\[
 |H_a(x)-H_a(T)|\le C\bigl(e^{-cT}+\ell_a(x-T)\bigr),
\]
with $C$ independent of $a,x,T$. For fixed $T$, the common-tree
coupling $W_a\uparrow W_1$ implies $p_a(T)\to p_1(T)>0$, and hence
$H_a(T)\to H_1(T)$. By Remark~\ref{rem:additive}, $H_1(T)\to\log C_0$ as
$T\to\infty$, where $C_0$ is the additive tail constant.
Taking $x=x_a$, first letting $a\uparrow1$ with $\ell_a x_a\to0$
and then letting $T\to\infty$, we obtain
$H_a(x_a)-H_1(x_a)\to0$. This proves the first assertion.

Differentiating $\vartheta(y)=\mu-R_1(y)$ at zero gives the stated
derivative. For finite $z$ we have $\ell_a x_a\to0$, and therefore
\[
 I_a(x_a)-\theta_1 x_a
 =\tfrac12\vartheta'(0)\ell_a x_a^2+o(\ell_a x_a^2).
\]
For $z=\infty$, monotonicity and the positive derivative at zero give
$\vartheta(y)-\theta_1\ge b\min(y,1)$ for some $b>0$. Integrating
over $[x_a/2,x_a]$ gives a lower bound of
$(b x_a/2)\min(\ell_a x_a/2,1)$ for $I_a(x_a)-\theta_1x_a$.
This tends to infinity. The conclusion follows from \eqref{eq:uniform-cross} and the
additive tail equivalent.
\end{proof}
\section{Numerical examples}
\label{sec:numerics}
In this section, we numerically illustrate the effect of the distribution of $V$ on the
workload tail, and examine the two scales arising as a constant multiplier
approaches one. Throughout the numerical examples we take $N\equiv m$
and $A\equiv A_0$. 
\paragraph{Computation of the workload tail.}
Let $W^{(n)}$ denote the workload obtained by starting the iteration at
zero and let
\[
 p^{(n)}(x)=\Prob(W^{(n)}>x),\qquad h^{(n)}(x)=e^{\mu x}p^{(n)}(x).
\]
We work with $h^{(n)}$ to avoid loss of numerical precision when the
probabilities of interest are small. For a nonnegative random variable $Z$
independent of $B$ and $t\geq0$, conditioning on $Z$ gives
\[
 e^{\mu t}\mathbb P(B+Z>t)
 =\mathbb E e^{\mu\min(t,Z)}
 =1+\mu\int_0^t e^{\mu y}\mathbb P(Z>y)\,dy.
\]
With $W^{(n)}$ independent of $(B,V)$, put
\[
 g^{(n+1)}(x)=e^{\mu x}\mathbb P(B-A_0+VW^{(n)}>x).
\]
Taking $Z=VW^{(n)}$ and $t=x+A_0$ in the conditioning identity gives
\begin{align}
 g^{(n+1)}(x)
 &=e^{-\mu A_0}\left(1+\mu\int_0^{x+A_0}
 \mathbb E\!\left[e^{-\mu y(1/V-1)}
 h^{(n)}(y/V)\mathbf 1_{\{V>0\}}\right]dy\right),
 \label{eq:numerical-b}\\
 h^{(n+1)}(x)
 &=g^{(n+1)}(x)\sum_{j=0}^{m-1}
 \left(1-e^{-\mu x}g^{(n+1)}(x)\right)^j .
 \label{eq:numerical-h}
\end{align}
The integrand inside the expectation is defined to be zero on $\{V=0\}$.
We start with $h^{(0)}(x)=0$. The finite sum in \eqref{eq:numerical-h}
follows from independence of the $m$ branches and avoids the subtraction
of two nearly equal numbers.

\paragraph{Finite-depth error.}
Under condition \eqref{eq:stability}, $\mathbb E W^q<\infty$ for every $q>0$. Put
$\rho(q)=\mathbb E N\,\mathbb E V^q$. If $\rho_q<1$, then
\begin{equation}
 \mathbb E|W-W^{(n)}|^q\leq \rho_q^n\,\mathbb E W^q.
 \label{eq:depth-error}
\end{equation}
Indeed, using the same marked tree for the two workloads gives
\[
 0\leq W-W^{(n+1)}
 \leq\max_{1\leq i\leq m} V_i|W_i-W_i^{(n)}|.
\]
Raising both sides to the power $q$, bounding the maximum by the sum
and conditioning on the marks at the root yields
$\mathbb E|W-W^{(n+1)}|^q\leq\rho_q\mathbb E|W-W^{(n)}|^q$.
Iteration gives \eqref{eq:depth-error}. Hence, for $\varepsilon>0$,
monotonicity and Markov's inequality imply
\[
 p(x+\varepsilon)-\frac{\rho_q^n\mathbb E W^q}{\varepsilon^q}
 \leq p^{(n)}(x)\leq p(x).
\]
In Example~\ref{ex:unit}, $\rho_q\geq3/2$ for all $q>0$. In this case
$p^{(n)}(x)\uparrow p(x)$ still follows from the construction in Section~\ref{sec:tails}.
The bound \eqref{eq:depth-error} controls the error due to truncation in depth alone.

\paragraph{Numerical implementation.}
The numerical evaluation of \eqref{eq:numerical-b} and
\eqref{eq:numerical-h} was performed on a uniform grid
of step size $\Delta$, using linear interpolation and
the composite trapezoidal rule. The profile was set equal
to zero beyond the truncation point $X_{\max}$.
For the beta distributed coefficients, we used
$V=1-U^{1/\beta}$, with $U$ uniformly distributed on
$(0,1)$, and applied Gauss--Legendre quadrature.
The iteration was terminated when
\[
 \max_{x\in\mathcal G}
 \frac{|\widehat h^{(n+1)}(x)-\widehat h^{(n)}(x)|}
 {1+\widehat h^{(n+1)}(x)}
 <2\times10^{-12}.
\]
The accuracy of the numerical procedure was assessed
by successive grid refinements and by comparison with
explicitly available distributions in the cases
$V\equiv0$ and, for $m=1$, $V\sim U(0,1)$ with
$A_0=0$ and $V\equiv1$ with $A_0=2$, taking $\mu=1$.

\paragraph{Effect of the multiplier distribution.}
For $m=2$ and $\mu=1$, Table~\ref{tab:tails} gives the rescaled tail
and its value after division by the factor $M(x)$ predicted by
Theorem~\ref{thm:endpoint} and Corollary~\ref{cor:examples}. We used
$(\Delta,X_{\max},Q)=(0.05,180,80)$ and $(0.025,260,140)$ and report
the latter results. The largest value of $|T_{\rm coarse}/T_{\rm fine}-1|$
over corresponding entries, evaluated before rounding, was approximately
$4.11\times10^{-4}$, attained for the beta distribution at $x=100$. The first three rows have
$A_0=1$, $\theta=1$ and respective factors $1$, $x^{2/e}$ and
$x^{3\pi/(2e^2)}\exp(2\sqrt{\pi x}/e)$. In the last row $A_0=4$ and
$V$ equals one with probability $3/4$ and is otherwise uniform.
Here $M(x)=x^\kappa$ with $\theta$ and $\kappa$ as in Example~\ref{ex:unit}.
\begin{table}[!htbp]
\centering
\small
\setlength{\tabcolsep}{4pt}
\begin{tabular}{@{}lrrr@{\quad}rrr@{}}
\toprule
& \multicolumn{3}{c}{$e^{\theta x}p(x)$}
& \multicolumn{3}{c}{$e^{\theta x}p(x)/M(x)$}\\
\cmidrule(lr){2-4}\cmidrule(l){5-7}
$V$ & $x=20$ & $x=50$ & $x=100$ & $x=20$ & $x=50$ & $x=100$\\
\midrule
$1/2$ & $1.8020$ & $1.8020$ & $1.8020$ & $1.8020$ & $1.8020$ & $1.8020$\\
Uniform & $8.7064$ & $16.5473$ & $27.2547$ & $0.9607$ & $0.9305$ & $0.9203$\\
$\mathrm{Beta}(1,1/2)$ & $1.4313\times10^3$ & $7.7823\times10^4$ & $5.5908\times10^6$
& $0.6211$ & $0.6350$ & $0.6432$\\
Mixture & $0.042875$ & $0.043276$ & $0.043614$
& $0.041333$ & $0.041255$ & $0.041227$\\
\bottomrule
\end{tabular}
\caption{Workload tails for $m=2$ and $\mu=1$. }
\label{tab:tails}
\end{table}

The constant and uniform multipliers have the same mean. Nevertheless,
at $x=100$ the tail for the uniform multiplier is approximately $15.1$
times that for the constant multiplier. For the beta distribution, it is
instructive to retain only the stretched-exponential correction.
At $x=20$, $50$ and $100$, the corresponding values of
$e^{x}p(x)\exp(-2\sqrt{\pi x}/e)$ are $4.1964$, $7.6970$ and $12.1296$,
respectively. Dividing also by $x^{3\pi/(2e^2)}$ gives $0.6211$,
$0.6350$ and $0.6432$. This illustrates the contribution of the
second term in the expansion for $\beta=1/2$.
The last row illustrates the effect of combining an atom
at one with a continuous component extending up to one.

\paragraph{Comparison with the additive workload.}
We now take $m=2$, $\mu=1$, $A_0=4$ and $V\equiv a$. For
$\ell_a=a^{-1}-1$, put
\[
 S_a(y)=-\ell_a\log p_a(y/\ell_a),\qquad
 Q_a(z)=\frac{p_a(z/\sqrt{\ell_a})}{p_1(z/\sqrt{\ell_a})}.
\]
Here $p_1$ denotes the additive workload tail. By Theorem~\ref{thm:crossover} and
Corollary~\ref{cor:additive-ratio}, as $a\uparrow1$,
\[
 S_a(y)\to I(y)=\int_0^y\vartheta(u)\,du,\qquad
 Q_a(z)\to \exp\{-\vartheta'(0)z^2/2\}.
\]
Solving \eqref{eq:local_theta} for the upper root
at $y=0$ gives gives $\theta_1\simeq0.956387043$
and $\vartheta'(0)=\theta_1(1-\theta_1)/[1-4(1-\theta_1)]
\simeq0.050525055$. Numerical integration gives $J_\star\simeq0.040237207$
and the values of $I(y)$ in Table~\ref{tab:cross}.

For each $a$, we computed the discounted and additive profiles on the
same grid, with $\Delta=0.025$ and $X_{\max}=2/\ell_a+70$.
The upper endpoints were $108$, $168$, $268$ and $468$, respectively.
If $\widehat h_a$ and $\widehat h_1$ denote the final rescaled profiles,
we evaluated $S_a(y)$ as $y-\ell_a\log\widehat h_a(y/\ell_a)$ and
$Q_a(z)$ as the ratio of the two profiles at $z/\sqrt{\ell_a}$,
using linear interpolation when necessary. Repeating the calculations
with $\Delta=0.0125$ and $X_{\max}=2/\ell_a+140$ left all displayed
digits unchanged. These comparisons do not provide a rigorous bound on
the numerical error.
\begin{table}[!htbp]
\centering
\small
\setlength{\tabcolsep}{10pt}
\begin{tabular}{@{}lrrrr@{}}
\toprule
& \multicolumn{2}{c}{$S_a(y)$} & \multicolumn{2}{c}{$Q_a(z)$}\\
\cmidrule(lr){2-3}\cmidrule(l){4-5}
$a$ & $y=1$ & $y=2$ & $z=1$ & $z=2$\\
\midrule
$0.950$ & $1.145558$ & $2.138395$ & $0.9203$ & $0.8417$\\
$0.980$ & $1.040322$ & $2.032104$ & $0.9414$ & $0.8616$\\
$0.990$ & $1.006702$ & $1.998112$ & $0.9519$ & $0.8731$\\
$0.995$ & $0.990154$ & $1.981373$ & $0.9591$ & $0.8817$\\
\midrule
Limit & $0.973777$ & $1.964803$ & $0.9751$ & $0.9039$\\
\bottomrule
\end{tabular}
\caption{The scaled negative logarithm of the discounted tail at $x=y/\ell_a$
and the discounted-to-additive tail ratio at $x=z/\sqrt{\ell_a}$.}
\label{tab:cross}
\end{table}

For instance, when $a=0.995$, the choice $z=2$ corresponds to
$x\simeq28.2$. At this threshold the discounted tail is already about
$12\%$ smaller than the additive tail. The choice $y=2$ corresponds to
$x=398$. Thus the comparison of the two tail probabilities reveals the
effect of discounting at considerably smaller thresholds than those
used to illustrate the transition of the decay rate.
\section*{Acknowledgements} I. Dimitriou gratefully acknowledges the Empirikion Foundation, Athens, Greece (\href{https://www.empirikion.gr/}{www.empirikion.gr}) for the financial support of this work. This work is dedicated to the memory of Antonis Kontis.
\bibliographystyle{abbrv}

\bibliography{mybibfileA}

\end{document}